\documentclass[11pt,a4paper,reqno]{amsart}

\usepackage[T1]{fontenc}
\usepackage{lmodern}
\usepackage{amssymb}
\usepackage{microtype}
\usepackage[width=149mm,height=226mm,centering,footskip=9mm]{geometry}
\usepackage[hidelinks]{hyperref}
\hypersetup{
  pdftitle={A uniform bound for the proportion of 2-elements in automorphism cosets},
  pdfauthor={Andrea Lucchini and Pablo Spiga}
}

\numberwithin{equation}{section}
\newtheorem{lemma}{Lemma}[section]
\newtheorem{theorem}[lemma]{Theorem}
\newtheorem{proposition}[lemma]{Proposition}
\newtheorem{corollary}[lemma]{Corollary}
\theoremstyle{remark}

\DeclareMathOperator{\Aut}{Aut}
\DeclareMathOperator{\Fix}{Fix}
\DeclareMathOperator{\GL}{GL}
\DeclareMathOperator{\Gal}{Gal}

\title[Automorphism cosets and 2-elements]
  {A uniform bound for the proportion of $2$-elements\\
   in automorphism cosets}
\author{Andrea Lucchini}
\address[Andrea Lucchini]{Dipartimento di Matematica
  \textquotedblleft Tullio Levi-Civita\textquotedblright,\newline
  Universit\`a degli Studi di Padova, Padova, Italy}
\author{Pablo Spiga}
\address[Pablo Spiga]{Dipartimento di Matematica e Applicazioni,\newline
  Universit\`a degli Studi di Milano-Bicocca, Milano, Italy}
\date{}

\begin{document}

\begin{abstract}
Let $S$ be a finite non-abelian simple group and let $g\in\Aut(S)$.
We prove that, if $gS$ contains an element of order divisible by an
odd prime, then the proportion of such elements in $gS$ is bounded
away from zero by an absolute constant. This answers a question of
Lucchini and Otmen and proves their conjecture on profinite groups
in which the set of $2$-elements has positive Haar measure.
\end{abstract}

\maketitle

\section{Introduction}\label{sec:introduction}

Let $S$ be a finite non-abelian simple group, identified
with its group of inner automorphisms, and let
$g\in\operatorname{Aut}(S)$.

For every odd prime $p$, Lucchini and Otmen
[LO, Lemma~9 and Corollary~12] proved that the proportion
of $p$-elements in the coset $gS$ is at most
\[
\frac{p}{2(p-1)}\leq\frac34.
\]
When $p=2$, this proportion can be equal to $1$, as
happens, for instance, in the non-trivial coset of
$\operatorname{Alt}(6)$ in $\mathrm{M}_{10}$.

Let
\[
d(S,g)=\frac{|\{s\in S\mid gs\text{ has order divisible
		by an odd prime}\}|}{|S|}.
\]
Thus $1-d(S,g)$ is the proportion of $2$-elements in $gS$.
Lucchini and Otmen [LO, Propositions~14 and~16] proved
that $S$ admits an automorphism $g$ with $d(S,g)=0$
if and only if $S$ is isomorphic to a member of
\[
\mathcal E=\{\operatorname{PSL}_2(3^{2^a})\mid a\geq1\}.
\]
They asked whether $d(S,g)$ is bounded away from zero
as $S$ ranges over the finite non-abelian simple groups
outside $\mathcal E$ and $g$ ranges over
$\operatorname{Aut}(S)$ [LO, Question~19].

We prove the following slightly stronger result.

\begin{theorem}\label{thm:main}
There exists a positive real number $\varepsilon$ such that, for
every finite non-abelian simple group $S$ and every $g\in\Aut(S)$,
either $d(S,g)=0$ or $d(S,g)\geq\varepsilon$.
\end{theorem}

The question in \cite{LO} arose in the study of $2$-elements in
profinite groups. Recall that an element of a profinite group is a
$2$-element if the closed subgroup it generates is a pro-$2$ group.
As a consequence of Theorem~\ref{thm:main}, we obtain
\cite[Conjecture~5]{LO}.

\begin{corollary}\label{cor:profinite}
Let $G$ be a profinite group in which the set of $2$-elements has
positive Haar measure. Then either $G$ has an open prosolvable
subgroup or, for every positive integer $k$, there exists an open
normal subgroup $N$ of $G$ such that at least $k$ composition factors
of $G/N$, counted with multiplicity, are isomorphic to members of
$\mathcal E$.
\end{corollary}

\begin{proof}
Suppose that the second conclusion does not hold and let $k$ be a
positive integer such that every finite continuous quotient of $G$
has fewer than $k$ composition factors in $\mathcal E$.
Let $\varepsilon$ be as in Theorem~\ref{thm:main}, with
$0<\varepsilon<1$, and put $\gamma=1-\varepsilon$.
By Theorem~\ref{thm:main} and \cite[Proposition~16]{LO}, if a finite
non-abelian simple group $S$ admits an automorphism $g$ such that
more than $\gamma|S|$ elements of $gS$ are $2$-elements, then
$S\in\mathcal E$. Thus each finite continuous quotient of $G$ has
fewer than $k$ such composition factors. By \cite[Theorem~18]{LO},
$G$ has an open prosolvable subgroup.
\end{proof}

\section{Classical groups in large dimension}\label{sec:classical}

\begin{lemma}\label{lem:counting}
Let $G=\langle S,g\rangle$ be a finite group acting on a finite
non-empty set $X$. Suppose that $S\unlhd G$ is transitive on $X$ and
let $b$ be the number of $S$-orbits on $X\times X$ fixed setwise by $g$. Let $D$ be a subset
of $gS$ invariant under conjugation by $S$. Then, for each $x\in X$,
\[
   \frac{|D|}{|S|}
   \geq \frac{1}{b}
   \left(\frac{|D\cap G_x|}{|gS\cap G_x|}\right)^{\!2}.
\]
\end{lemma}

\begin{proof}
Fix $x\in X$. As $S$ is transitive on $X$, there exists $s\in S$
with $(x^g)^s=x$. Thus $gs$ fixes $x$ and $gS\cap G_x=gsS_x$. Therefore, $|gS\cap G_x|=|S_x|=|S|/|X|$ and $|X|=|S|/|gS\cap G_x|$.
For each $y\in X$, choose $t_y\in S$ with $x^{t_y}=y$. Since $D^{t_y}=D$
and $G_x^{t_y}=G_{x^{t_y}}=G_y$, the map $h\mapsto h^{t_y}$ is a bijection
from $D\cap G_x$ to $D\cap G_y$. Therefore, $|D\cap G_x|=|D\cap G_y|$.

For $h\in gS$, write $\Fix_X(h)=\{y\in X\mid y^h=y\}$. Counting the pairs
$(h,y)\in D\times X$ with $y^h=y$, first by $h$ and then by $y$, gives
\begin{equation}\label{eq:points}
   \sum_{h\in D}|\Fix_X(h)|
   =\sum_{y\in X}|D\cap G_y|
   =|X|\,|D\cap G_x|
   =|S|\,\frac{|D\cap G_x|}{|gS\cap G_x|}.
\end{equation}

We now count the triples $(h,y,z)\in gS\times X\times X$ with
$y^h=y$ and $z^h=z$. For fixed $h$ there are $|\Fix_X(h)|^2$ choices for
$(y,z)$. To count in the other order,
let $\mathcal O$ be an $S$-orbit on $X\times X$ and fix
$\alpha=(y,z)\in\mathcal O$. 
Since $g$ normalises $S$, the set $\mathcal O^g$ is the $S$-orbit
containing $\alpha^g$. Thus there exists $s\in S$ with
$\alpha^{gs}=\alpha$ if and only if $\mathcal O^g=\mathcal O$.
In particular, $\mathcal O$ contributes no triples if
$\mathcal O^g\neq\mathcal O$.

Suppose that $\mathcal O^g=\mathcal O$. Choose $s_0\in S$
with $\alpha^{gs_0}=\alpha$. As above, we have $gS\cap G_\alpha=gs_0S_\alpha$.
Hence precisely $|S_\alpha|=|S|/|\mathcal O|$
elements of $gS$ fix $\alpha$.
Summing over the $|\mathcal O|$ choices
of $\alpha$, we see that $\mathcal O$ contributes exactly $|S|$ triples.
By the definition of $b$, we obtain
\begin{equation}\label{eq:pairs}
   \sum_{h\in gS} |\Fix_X(h)|^2=b|S|.
\end{equation}
Observe that $b\geq 1$, since the diagonal is an $S$-orbit
fixed setwise by $g$.

Finally, summing $2|\Fix_X(h)||\Fix_X(k)|\leq |\Fix_X(h)|^2+|\Fix_X(k)|^2$ over all ordered
pairs $(h,k)\in D\times D$ and dividing by $2$, we obtain
\[
   \left(\sum_{h\in D} |\Fix_X(h)|\right)^{\!2}
   \leq |D|\sum_{h\in D}|\Fix_X(h)|^2
   \leq |D|\sum_{h\in gS}|\Fix_X(h)|^2.
\]
Substituting \eqref{eq:points} and \eqref{eq:pairs} and dividing by
$b|S|^2$ proves the assertion.
\end{proof}

\begin{lemma}\label{lem:semilinear}
Let $K$ be a finite field and let $\sigma$ be an automorphism of $K$.
Then the
proportion of $A\in\GL_3(K)$ for which the projective semilinear transformation induced by  $A\sigma$ has order divisible
by an odd prime is at least $2/7$.
\end{lemma}

\begin{proof}
Let $V=K^3$ and $G=\GL_3(K)$. We regard the elements of $V$ as row
vectors and let $\sigma$ act on $V$ coordinatewise, so that
$v^{A\sigma}=(vA)^\sigma$. Let $e=|\sigma|$. The natural homomorphism
\[\mathrm{P}\Gamma\mathrm{L}(V)\longrightarrow\Aut(K),\qquad
   [A\theta]\longmapsto\theta,
\]
has kernel $\operatorname{PGL}(V)$. Here $[A\theta]$ denotes the
projective semilinear transformation induced by $A\theta$, where
$A\in G$ and $\theta\in\Aut(K)$. Thus $e$ divides the order of
$[A\sigma]$ for every $A\in G$. If $e$ has an odd prime divisor,
the proportion in the statement is $1$. Hence we may assume that
$e$ is a power of $2$.

Let $F=\mathbb F_r=\{k\in K\mid k^\sigma=k\}$ be the fixed field of $\sigma$. Then
$K=\mathbb F_{r^e}$ and $\Gal(K/F)=\langle\sigma\rangle$.
We use the standard properties of finite fields in
\cite[Chapter~2, Sections~1--3]{LN}. Set $E=\mathbb F_{r^{3e}}$ and $L=\mathbb F_{r^3}$,
and regard $K$ and $L$ as subfields of $E$. Since $e$ is a power of
$2$, we have $\gcd(3,e)=1$ and hence $K\cap L=F$ and $KL=E$.
The restriction map from $\Gal(E/L)$ to $\Gal(K/F)$ is injective
since $KL=E$. As both groups have order $e$, it is an isomorphism.
Thus $\sigma$ has a
unique extension $\tau$ to $E$ fixing $L$ pointwise, and
$\Gal(E/L)=\langle\tau\rangle$. 

We recall that the norm ${\bf N}_{E/L}:E\to L$ is given by
\[
   \mathrm {\bf N}_{E/L}(t)=\prod_{i=0}^{e-1}t^{\tau^i}
   =\prod_{i=0}^{e-1}t^{r^{3i}}
   =t^{\frac{r^{3e}-1}{r^3-1}},
\]
since $\tau$ and the map $v\mapsto v^{r^3}$ both generate $\Gal(E/L)$.
In particular, the norm of a generator of $E^\times$ has order
$r^3-1$ and hence the norm map is surjective.

Since $[E:K]=3$, we may identify $V$ with $E$ as a vector space over
$K$. For $c\in E$, let $m_c$ denote the $K$-linear map defined by
$v^{m_c}=vc$.  Given $a\in L\setminus F$, we construct an element $h_a\in G\sigma$
with $h_a^e=m_a$.  Choose $t_a\in E^\times$
with $\mathrm {\bf N}_{E/L}(t_a)=a$ and define $h_a$ by
\[
   v^{h_a}=t_a v^\tau,\qquad \textrm{for every }v\in E.
\]
The map $h_a$ is additive and bijective. Since $\tau$ restricts to
$\sigma$ on $K$, we have $(vc)^{h_a}=v^{h_a}c^\sigma$ for every
$c\in K$. Thus $h_a\in G\sigma$. Moreover,
\[
   v^{h_a^e}=\left(\prod_{i=0}^{e-1}t_a^{\tau^i}\right)v^{\tau^e}
   =av=v^{m_a}
\]
and hence $h_a^e=m_a$.

We claim $\mathbf C_G(h_a)=\{m_c\mid c\in L^\times\}$. Indeed, since $a\notin K$ and
$[E:K]=3$ is prime, we have $K[a]=E$. Every element of $G$ centralising $h_a$ also
centralises $h_a^e=m_a$. Being $K$-linear, it therefore commutes with
multiplication by every element of $K[a]=E$. Thus it is $E$-linear
and hence is of the form $m_c$ for some $c\in E^\times$. Conversely,
for each $c\in E^\times$ we have $v^{m_c h_a}=t_a c^\tau v^\tau$ and $v^{h_a m_c}=t_a c v^\tau$.
Hence $m_c$ centralises $h_a$ if and only if $c^\tau=c$, that is,
$c\in L^\times$. This proves the claim. In particular, the $G$-conjugacy class $h_a^G$ has cardinality 
$$\frac{|G|}{|{\bf C}_G(h_a)|}=\frac{|G|}{|L^\times|}=\frac{|G|}{r^3-1}.$$

Suppose that $a,b\in L\setminus F$ and that $h_a$ and $h_b$ are
$G$-conjugate. Taking $e$-th powers, we see that $m_a$ and $m_b$ are
$G$-conjugate. Let $p$ be the minimal polynomial of $a$ over $K$.
Since $K[a]=E$, the polynomial $p$ has degree $3$. Write $p(X)=\sum_{i=0}^3 c_iX^i$, with $c_i\in K$. We have,
for every $v\in E$,
\[
   v^{p(m_a)}
   =\sum_{i=0}^3 c_i v^{m_a^i}
   =\sum_{i=0}^3 c_i va^i
   =vp(a)
   =v^{m_{p(a)}}.
\]
Thus $p(m_a)=m_{p(a)}=0$. Hence, by conjugacy, $m_{p(b)}=p(m_b)=0$.
Thus $p(b)=0$, so for each $a$ there are at most three choices for $b$,
including $a$ itself. It follows that the $r^3-r$ elements of
$L\setminus F$ give rise to at least $(r^3-r)/3$ distinct
$G$-conjugacy classes in $G\sigma$.

Summing up, the proportion of elements of $G\sigma$ that are $G$-conjugate to some $h_a$, for some $a\in L\setminus F$, is at least
\[
   \frac{1}{|G|}\,\frac{r^3-r}{3}\,\frac{|G|}{r^3-1}
   =\frac{1}{3}\left(1-\frac{1}{r^2+r+1}\right)
   \geq\frac{2}{7},
\]
where the last inequality follows from $r\geq 2$.

It remains to prove that the projective semilinear transformation induced by $h_a$ has order divisible by some odd prime, for every $a\in L\setminus F$.
For a positive integer $j$, the map $m_a^j$ fixes the $1$-dimensional
$K$-subspace spanned by $1$ if and only if $a^j\in K^\times$.
In this case $m_a^j$ is a scalar map and hence fixes every
$1$-dimensional $K$-subspace of $E$. Since $a\in L^\times$ and
$K\cap L=F$, the projective order of $m_a$ is therefore the order
of $aF^\times$ in $L^\times/F^\times$.
Since $a\notin F$, this order is a non-trivial divisor of the odd integer
\[
   |L^\times:F^\times|=\frac{r^3-1}{r-1}=r^2+r+1.
\]
As $h_a^e=m_a$, the projective order of $m_a$ divides that of $h_a$.
Thus the latter is divisible by an odd prime.
\end{proof}

\begin{proposition}\label{prop:classical}
Let $S$ be a finite simple classical group of natural dimension
$n\geq 14$. Then, for every
$g\in\Aut(S)$, the proportion of elements of $gS$ having order
divisible by an odd prime is at least $2/245$.
\end{proposition}

\begin{proof}
As usual, we regard orthogonal groups of odd dimension in even
characteristic as symplectic groups. Let $G=\langle S,g\rangle$ and let $D$ be the
set of elements of $gS$ having order divisible by an odd prime.

We shall construct a non-empty set $X$ on which $G$ acts and $S$ is
transitive. As in Lemma~\ref{lem:counting}, let $b$ be the number of
$S$-orbits on $X\times X$ fixed setwise by $g$. Since $D$ is invariant
under conjugation by $S$, Lemma~\ref{lem:counting} shows that it
suffices to prove that, for some $x\in X$,
\begin{equation}\label{eq:classical}
   b\leq 10\qquad\text{and}\qquad
   \frac{|D\cap G_x|}{|gS\cap G_x|}\geq\frac{2}{7}.
\end{equation}

\medskip
\noindent\textbf{Step 1. The choice of $X$ and the transitivity of $S$. }
Let $V$ be the natural $n$-dimensional vector space over $K$, where
$K=\mathbb F_{q^2}$ when $S$ is a unitary group and $K=\mathbb F_q$
otherwise. We use the description of $\Aut(S)$ in
\cite[Theorem~1.6.21]{BHR}. The exceptions in this theorem do not
arise since $n\geq 14$.

\smallskip
\noindent\emph{Linear groups.}
Suppose that $S=\operatorname{PSL}_n(q)$. Every
automorphism of $S$ is induced by a projective semilinear
transformation or by a duality. In the latter case, inclusion is
reversed and a subspace of dimension $d$ is mapped to a subspace
of dimension $n-d$. If $g$ preserves dimensions, let $X$ be the set
of $3$-dimensional subspaces $U$ of $V$. If $g$ is a duality, let $X$
be the set of flags $(U,W)$ of $V$ with $U<W$, $\dim U=3$ and
$\dim W=n-3$. Thus $G$ acts on $X$, with
$(U,W)^h=(W^h,U^h)$ when $h\in G$ is a duality.

For each of two given elements of $X$, choose an ordered basis of $V$
whose first $3$ vectors span $U$ and, in the flag case, whose first
$n-3$ vectors span $W$. By multiplying one vector of
the second basis by a suitable non-zero scalar, we may assume that
the linear map sending the first basis to the second has determinant
$1$. Thus $S$ is transitive on $X$.

\smallskip
\noindent\emph{Symplectic, unitary and orthogonal groups.}
Let $X$ be the set of totally singular $3$-dimensional subspaces of $V$,
where in the symplectic and unitary cases we mean totally isotropic
subspaces. As $n\geq 14$, the Witt index of $V$ is at least $6$ and
hence $X$ is non-empty. Every automorphism of $S$ is induced by a
semilinear similarity of the defining form and hence $G$ acts on $X$. It remains to prove that $S$ is transitive on $X$.

Let $I$ be the group of all linear isometries of $V$ and let $J$ be
$\operatorname{Sp}(V)$, $\operatorname{SU}(V)$ or $\Omega(V)$,
respectively, so that $S$ is the projective image of $J$. We denote
by $\beta$ the alternating form, the hermitian form or the polar form
of the quadratic form $Q$, respectively. Observe that $\beta$ is
non-degenerate in all cases.

We claim that every linear isometry between two subspaces of $V$
of dimension at most $6$ extends to an element of $J$. Since every
linear isomorphism between two elements of $X$ is an isometry, the
transitivity of $S$ on $X$ follows from this claim. (We shall use this
claim again in Steps~2 and~3.)
By Witt's lemma \cite[Proposition~2.1.6]{KL}, such an isometry extends to
an element of $I$. Let $Y$ be the domain of the isometry and let
$I_{(Y)}$ be the pointwise stabiliser of $Y$ in $I$. It suffices to
prove that $I=I_{(Y)}J$.
Indeed, if the extension is $uv$, with $u\in I_{(Y)}$ and $v\in J$,
then $y^{uv}=y^v$, for every $y\in Y$.

In the symplectic case $I=J$ and hence the claim immediately follows. For the other two cases, observe that
the radical of the restriction of $\beta$ to $Y^\perp$ is
$Y^\perp\cap Y$. Thus, if $T$ is a complement of $Y^\perp\cap Y$
in $Y^\perp$, then $\beta$ is non-degenerate on $T$ and
\[
   \dim T=n-\dim Y-\dim(Y^\perp\cap Y)\geq n-2\dim Y\geq 2.
\]
In the unitary case, $T$ contains a non-degenerate $1$-dimensional
subspace $Z$ by \cite[Proposition~1.5.29]{BHR}.
For every $\lambda\in K^\times$ with $\lambda^{q+1}=1$,
the linear map acting as multiplication by $\lambda$ on $Z$ and as
the identity on $Z^\perp$ lies in $I_{(Y)}$ and has determinant
$\lambda$. As the determinant of every element of $I$ has norm $1$
and $J$ is the kernel of the determinant map on $I$, we obtain
$I=I_{(Y)}J$.

In the orthogonal case, $I$ is generated by the reflections in
non-singular vectors \cite[Proposition~1.6.9]{BHR}. Moreover, $I/J$
is abelian. Indeed, by \cite[Definitions~1.6.10 and~1.6.13]{BHR},
when $q$ is odd, $J$ is the common kernel of the determinant and
the spinor norm, whereas, when $q$ is even, $J$ has index $2$ in $I$.
We first show that, for every $c\in K$, there exists $w\in T$
with $Q(w)=c$. If $q$ is even, then $Q$ does not vanish identically
on $T$, since $\beta$ is non-degenerate on $T$. Choose $v\in T$ with
$Q(v)\neq 0$. As every element of $K$ is a square, $Q(av)=a^2Q(v)$
ranges over $K$ as $a$ ranges over $K$. If $q$ is odd, let $v_1,v_2$
be two distinct vectors of an orthogonal basis of $T$ and let
$\lambda=Q(v_1)$ and $\mu=Q(v_2)$. Then $\lambda,\mu\neq 0$. Given
$c\in K$, the two sets $\{\lambda a^2\mid a\in K\}$ and $\{c-\mu a^2\mid a\in K\}$
have cardinality $(q+1)/2$ and hence intersect. Thus there exist
$a_1,a_2\in K$ with $Q(a_1v_1+a_2v_2)=\lambda a_1^2+\mu a_2^2=c$.

Now, given a non-singular vector $v\in V$, choose $w\in T$ with
$Q(w)=Q(v)$. By Witt's lemma, some element of $I$ maps $v$ to $w$.
Thus the reflections in $v$ and $w$ are conjugate in $I$ and hence
have the same image in $I/J$, because $I/J$ is abelian. Since $w\in Y^\perp$, the reflection
in $w$ fixes $Y$ pointwise. Thus the image of $I_{(Y)}$ in $I/J$
contains the image of every reflection in $I$. It follows that
$I=I_{(Y)}J$, proving our claim.

\medskip
\noindent\textbf{Step 2. The upper bound on $b$. }
We count the $S$-orbits on $X\times X$ fixed setwise by $g$.

\nobreak\smallskip
\noindent\emph{Linear groups.}
Suppose first that $g$ preserves dimensions. The $S$-orbit of
$(U,U')\in X\times X$ is determined by $\dim(U\cap U')$. Indeed,
extend a basis of $U\cap U'$ separately to bases of $U$ and $U'$
and complete their union to a basis of $V$. As in Step~1, we may
rescale one basis vector to obtain a map of determinant $1$.
Thus $b\leq 4$.

Suppose now that $g$ is a duality. We claim that the $S$-orbit of a pair of flags $(U,W),(U',W')$ is
determined by the four integers
\[
   \dim(U\cap U'),\quad \dim(U\cap W'),\quad
   \dim(W\cap U'),\quad \dim(W\cap W').
\]
Indeed, the two flags admit a common ``adapted'' basis. To see this,
extend a basis of $U\cap U'$ separately to bases of $U\cap W'$ and
$W\cap U'$ and complete their union to a basis of $W\cap W'$. Now
extend this basis to bases of $W$ and $W'$ containing bases of $U$
and $U'$, respectively, and complete their union to a basis of $V$.

The four integers determine the number of vectors added at each step.
Thus two pairs of flags giving rise to the same four integers are in
the same $\GL(V)$-orbit. As in Step~1, rescaling one basis vector
gives a map of determinant $1$, proving our claim.

For any two subspaces $A$ and $B$ of $V$, we have
$A^g\cap B^g=(A+B)^g$ and hence
\[
   \dim(A^g\cap B^g)=n-\dim A-\dim B+\dim(A\cap B).
\]
Suppose that the $S$-orbit of our pair of flags is fixed setwise by
$g$. Since $(U,W)^g=(W^g,U^g)$, applying the above equality to
the first two integers gives
\[
   \begin{aligned}
   \dim(U\cap U')&=\dim(W^g\cap (W')^g)=\dim(W\cap W')-(n-6),\\
   \dim(U\cap W')&=\dim(W^g\cap (U')^g)=\dim(W\cap U').
   \end{aligned}
\]
Thus the first two integers determine the other two. Since
$0\leq\dim(U\cap U')\leq\dim(U\cap W')\leq 3$, we obtain
$b\leq 4+3+2+1=10$.

\smallskip
\noindent\emph{Symplectic, unitary and orthogonal groups.}
Given $(U,W)\in X\times X$, let $i=\dim(U\cap W)$ and
$j=3-\dim(U\cap W^\perp)$. We claim that
$i$ and $j$ determine the $S$-orbit of $(U,W)$. Indeed, choose bases
$u_1,u_2,u_3$ of $U$ and $w_1,w_2,w_3$ of $W$ with $u_s=w_s$ for
$1\leq s\leq i$. Consider the matrix
\[
   M=\bigl(\beta(u_s,w_t)\bigr)_{1\leq s,t\leq 3}.
\]
In the unitary case we take $\beta$ to be linear in the first
variable. Then, for every $(a_1,a_2,a_3)\in K^3$, we have $(a_1,a_2,a_3)M=0$ if and only if $a_1u_1+a_2u_2+a_3u_3\in U\cap W^\perp$.
Thus $M$ has rank $j$. Since $U\cap W$ is perpendicular to $U+W$,
the first $i$ rows and the first $i$ columns of $M$ are zero. If
$i<3$, by changing the bases of the two complements of $U\cap W$, we may take
the remaining $(3-i)\times(3-i)$ submatrix to be
$\operatorname{diag}(I_j,0)$. This holds also in the unitary case,
since $a\mapsto a^q$ is an automorphism of $K$. Thus $i$ and $j$
determine the form on $U+W$ with respect to the resulting basis.
In the orthogonal case
this follows also in characteristic $2$, since
\[
   Q(u+w)=Q(u)+Q(w)+\beta(u,w)=\beta(u,w),
   \qquad\textrm{for every }u\in U,\ w\in W.
\]
Consequently, two pairs with the same $i$ and $j$ give rise to an
isometry between their sums mapping the first pair to the second.
As $\dim(U+W)\leq 6$, by the claim in Step~1 this isometry extends
to an element of $J$. Since $0\leq i\leq 3$ and $0\leq j\leq 3-i$,
we obtain $b\leq 4+3+2+1=10$.

\medskip
\noindent\textbf{Step 3. The lower bound on the proportion in $gS\cap G_x$. }
Fix $x\in X$. Write $x=(U,W)$ if $S=\operatorname{PSL}_n(q)$
and $g$ is a duality, and $x=U$ otherwise. Let $\Pi$ be the set of $1$-dimensional subspaces
of $U$. To apply Lemma~\ref{lem:semilinear}, we first choose a
subgroup $R$ of $S_x$ inducing $\operatorname{PGL}(U)$ on $\Pi$.

\smallskip
\noindent\emph{Linear groups.}
If $g$ preserves dimensions, take $R=S_x$. Given $A\in\GL(U)$,
choose a complement $U_0$ of $U$ in $V$ and $B\in\GL(U_0)$ with
$\det B=(\det A)^{-1}$. Then $\operatorname{diag}(A,B)$ has
determinant $1$ and hence $R$ induces $\operatorname{PGL}(U)$ on $\Pi$.

Suppose now that $g$ is a duality. Let $\Lambda$ be the set of hyperplanes of $V$ containing $W$.
Every $h\in gS\cap G_x$ is a duality and hence $U^h=W$ and $W^h=U$. Thus
$h$ interchanges $\Pi$ and $\Lambda$. For this reason we take $R$ to
be the kernel of the action of $S_x$ on $\Lambda$.

Choose a basis of $V$ as in Step~1. Given $A\in\GL_3(K)$, choose
$B\in\GL_{n-6}(K)$ with $\det B=(\det A)^{-1}$. Then
$\operatorname{diag}(A,B,I_3)$ has
determinant $1$ and induces the identity on $V/W$. Thus its image in
$S$ belongs to $R$ and induces on $\Pi$ the projective transformation
determined by $A$. In particular, $R$ induces $\mathrm{PGL}(U)$ on $\Pi$.

\smallskip
\noindent\emph{Symplectic, unitary and orthogonal groups.}
Here we take $R=S_x$. Indeed, every element of $\GL(U)$ is an
isometry of $U$ and hence extends to an element of $J$ by the claim
in Step~1. Thus $R$ induces $\operatorname{PGL}(U)$ on $\Pi$.

\smallskip
\noindent\emph{Counting in the cosets of $R$.}
Since $R\leq S_x$, the set $gS\cap G_x$ is a union of right cosets
of $R$. Hence, to prove the second inequality in~\eqref{eq:classical},
it suffices to show that
\[
   |D\cap Rh|\geq \frac{2}{7}|R|,\qquad
   \textrm{for every }h\in gS\cap G_x.
\]
Fix $h\in gS\cap G_x$. Let $k=2$ if $h$ is a duality and $k=1$
otherwise. Then $h^k$ stabilises $U$ and induces a projective
semilinear transformation on $\Pi$. We claim that, for every $s\in R$,
the elements $(sh)^k$ and $sh^k$ induce the same permutation on $\Pi$.
This is clear if $k=1$. If $k=2$, then, for every $P\in\Pi$, we have
$P^{sh}\in\Lambda$. As $s$ fixes every element of $\Lambda$, we obtain
\[
   P^{(sh)^2}=(P^{sh})^{sh}=(P^{sh})^h=P^{sh^2}.
\]

Fix a basis of $U$ and let $A\sigma$ induce the action of $h^k$ on
$\Pi$, where $A\in\GL_3(K)$ and $\sigma$ is an automorphism of $K$.

Let $N$ be the kernel of the action of $R$ on $\Pi$. We count the
pairs $(s,B)\in R\times\GL_3(K)$ such that $s$ and $B$ induce the
same permutation on $\Pi$. For each $s\in R$, there are exactly
$|K|-1$ choices for $B$, since the matrices inducing a given
projective linear transformation are scalar multiples of one another.
For each $B\in\GL_3(K)$, there are exactly $|N|$ choices for $s$,
since $R$ induces $\operatorname{PGL}(U)$ on $\Pi$. Therefore,
\[
   |R|(|K|-1)=|N|\,|\GL_3(K)|.
\]
For each such pair $(s,B)$, the action of $(sh)^k$ on $\Pi$ is
induced by $(BA)\sigma$. As $B$ varies over $\GL_3(K)$, so does $BA$.
Hence, by Lemma~\ref{lem:semilinear}, for at least $2|\GL_3(K)|/7$
choices of $B$, the permutation induced by $(BA)\sigma$ on $\Pi$
has order divisible by an odd prime. For each of the corresponding
$|N|$ choices of $s$, this order divides the order of $(sh)^k$ and
hence that of $sh$. Thus $sh\in D$. Counting these pairs, we obtain
\[
   |D\cap Rh|(|K|-1)\geq\frac{2}{7}|\GL_3(K)|\,|N|
   =\frac{2}{7}|R|(|K|-1).
\]
This proves the second inequality in~\eqref{eq:classical} and hence,
by Lemma~\ref{lem:counting},
\[
   d(S,g)=\frac{|D|}{|S|}\geq
   \frac{1}{10}\left(\frac{2}{7}\right)^2=\frac{2}{245}.\qedhere
\]
\end{proof}

\section{Groups of Lie type of bounded rank}\label{sec:bounded}
\begin{lemma}\label{lem:matrices}
Let $K$ be a finite field of characteristic $p$, let $S$ be a
non-abelian simple subgroup of $\GL_n(K)$ and let $g\in\Aut(S)$.
Suppose that there exists $c\in S$ with $c^g\in c^S$,
$\gcd(|c|,2p)=1$ and $|c|>n^{2n-2}$. Then $d(S,g)\geq 1/(2\,n!)$.
\end{lemma}

\begin{proof}
Let $G=\langle S,g\rangle$. If $|G:S|$ has an odd prime divisor,
then every element of $gS$ has order divisible by this prime and
$d(S,g)=1$. Thus we may assume that $|G:S|$ is a power of $2$. We consider eigenvalues and eigenspaces over an
algebraic closure of $K$.

We first show that there exists a non-trivial element
$c'\in\langle c\rangle$ such that, for any two distinct eigenvalues
$\lambda,\mu$ of $c'$, the order of $\lambda/\mu$ is greater than
$n^2$. Let $c_0=c$. If $c_i$ has two distinct eigenvalues
$\lambda,\mu$ such that $\lambda/\mu$ has order $e\leq n^2$,
let $c_{i+1}=c_i^e$. Observe that $c_{i+1}$ has fewer distinct
eigenvalues than $c_i$, since $\lambda^e=\mu^e$. Thus this process
terminates after at most $n-1$ steps. Moreover,
\[
   |c_i|\geq\frac{|c|}{n^{2i}}>n^{2(n-1-i)}.
\]
Therefore, the element $c'$ obtained at the end of this process
is non-trivial and hence is not a scalar matrix, since $S$ has
trivial centre. As $c'\in\langle c\rangle$, we still have
$(c')^g\in (c')^S$ and $\gcd(|c'|,2p)=1$.
For the remainder of the proof, we denote $c'$ by $c$.

Let $X=c^S$ and, for $x\in X$, let $Y_x=\{h\in gS\mid x^h=x\}$.
Since $c^g\in X$, $G$ acts on $X$ and $|Y_x|=|S|/|X|$. Let $M$ be
the largest divisor of $|G|$ having no prime divisors other than $2$
and $p$. As $|G:S|$ is a power of $2$, for every $h\in gS$ we have
$h^M\in S$. Thus we may regard $h^M$ as a matrix, even when $g$
is not induced by a linear transformation. Moreover, the order of
$h^M$ is relatively prime to $2p$ and hence $h^M$ is diagonalisable.

Fix $x\in X$. We claim that, for at least half the elements $h$ of
$Y_x$,
\begin{equation}\label{eq:scalar}
        x\text{ acts as a scalar on each eigenspace of }h^M.
\end{equation}
Indeed, fix $h\in Y_x$. Since $x$ and $h^M$ commute and are
diagonalisable, we may choose a basis with respect to which
$x=\operatorname{diag}(\lambda_1,\ldots,\lambda_n)$ and
$h^M=\operatorname{diag}(a_1,\ldots,a_n)$.
As $x^h=x$, for every integer $j$ we have
\[
       (x^jh)^M=x^{jM}h^M
       =\operatorname{diag}(\lambda_1^{jM}a_1,\ldots,\lambda_n^{jM}a_n).
\]
For each eigenvalue $\mu$ of $(x^jh)^M$, the corresponding
eigenspace is spanned by the basis vectors whose indices $s$
satisfy $\lambda_s^{jM}a_s=\mu$. Hence $x$ acts as a scalar on
this eigenspace if and only if the $\lambda_s$ are equal for all
such $s$. Thus \eqref{eq:scalar} fails with $x^jh$ in place of $h$
if and only if, for some $s<t$, we have
$\lambda_s^{jM}a_s=\lambda_t^{jM}a_t$ and $\lambda_s\ne\lambda_t$.
The above equality is equivalent to
\[
     \bigl((\lambda_s/\lambda_t)^M\bigr)^j=a_t/a_s.
\]
By our choice of $c$ and since $x\in c^S$, the order of
$\lambda_s/\lambda_t$ is greater than $n^2$ whenever
$\lambda_s\ne\lambda_t$. The order of $\lambda_s/\lambda_t$ divides $|x|$ and hence is
relatively prime to $M$. Therefore, when $\lambda_s\ne\lambda_t$,
we have
\[
   \operatorname{ord}\bigl((\lambda_s/\lambda_t)^M\bigr)
   =\operatorname{ord}(\lambda_s/\lambda_t)>n^2.
\]%
It follows that each pair $s<t$ excludes at most one of the $n^2$
integers $0\leq j<n^2$. Since $\binom{n}{2}<n^2/2$, at least
half of these integers give an element $x^jh$ satisfying
\eqref{eq:scalar}. For each fixed $j$, the map $h\mapsto x^jh$
permutes $Y_x$. Hence, as $h$ and $j$ vary, each element of $Y_x$
occurs exactly $n^2$ times as $x^jh$, proving our claim.

Let $\mathcal P$ be the set of pairs $(x,h)$ with $x\in X$ and
$h\in Y_x$ satisfying~\eqref{eq:scalar}. Counting these pairs
according to their first entry, we obtain
\[
   |\mathcal P|\geq\frac{1}{2}\sum_{x\in X}|Y_x|
   =\frac{|S|}{2}.
\]

We now count the same pairs according to their second entry.
If $(x,h)\in\mathcal P$, then $h^M\ne 1$, for otherwise
\eqref{eq:scalar} would imply that $x$ is a scalar matrix.
Since $h^M$ has odd order, the order of $h$ is divisible by an
odd prime. Thus, by the definition of $d(S,g)$, there are at most
$|S|d(S,g)$ choices for $h$.

Fix such an $h$ and choose an eigenbasis of $h^M$. By
\eqref{eq:scalar}, every $x$ with $(x,h)\in\mathcal P$ is diagonal
with respect to this same basis. Since $x\in c^S$, the diagonal
entries are the eigenvalues of $c$, counted with multiplicity,
in some order. Thus, for each such $h$, there are at most $n!$
choices for $x$. Consequently,
\[
   \frac{|S|}{2}\leq|\mathcal P|\leq n!\,|S|d(S,g),
\]
and hence $d(S,g)\geq 1/(2\,n!)$, as required.
\end{proof}

By the absolute rank of a group of Lie type we mean the rank
of the underlying root system.

\begin{proposition}\label{prop:bounded}
For each positive integer $\ell$ there exists a positive real number
$\varepsilon_\ell$ such that, if $S$ is a finite non-abelian simple
group of Lie type of absolute rank at most $\ell$ and $g\in\Aut(S)$,
then either $d(S,g)=0$ or $d(S,g)\geq\varepsilon_\ell$.
\end{proposition}

\begin{proof}
Suppose that $d(S,g)>0$. As $d(S,g)\geq 1/|S|$, we may exclude any
finite number of groups. Moreover, since the absolute rank of $S$ is bounded, there are only
finitely many possibilities for the underlying root system
$\Phi$ and hence we may fix $\Phi$. 

\medskip
\noindent\textbf{Step 1. The group $S$ and the coset $gS$. }
We first realise $S$ as a subgroup of a Chevalley group $L$
and then choose a representative $h$ of $gS$ induced by an
automorphism of $L$.

We use the matrix construction of the Chevalley groups in
\cite[Section~4.4]{C}. Let $K$ be a finite field of characteristic
$p$ and let $L$ be the Chevalley group of type $\Phi$ over $K$ in
this construction. Thus
\[
          L\leq\GL_n(K),\qquad n=|\Phi|+\operatorname{rank}(\Phi),
\]
and $L$ is generated by the root elements $x_\alpha(t)$, with
$\alpha\in\Phi$ and $t\in K$. Let $U_+$ and $U_-$ be the subgroups
generated by the root elements corresponding to the positive and
to the negative roots, respectively. Write $\varphi$ for the
automorphism obtained by raising each matrix entry to the $p$th
power. Thus $x_\alpha(t)^\varphi=x_\alpha(t^p)$.

For each symmetry of the Dynkin diagram preserving root lengths,
we take the ordinary graph automorphism $\beta$ given by
\[
      x_\alpha(t)^\beta=x_{\alpha^\beta}(\epsilon_\alpha t),
      \qquad \epsilon_\alpha=\epsilon_{-\alpha}\in\{1,-1\}.
\]
Moreover, we may choose $\beta$ so that $\epsilon_\alpha=1$ for
every simple root $\alpha$, see \cite[Section~2, p.~242]{NS}.
A diagonal automorphism $d$ maps $x_\alpha(t)$ to
$x_\alpha(\lambda_\alpha t)$, where $\lambda_\alpha\in K^\times$
and $\lambda_{-\alpha}=\lambda_\alpha^{-1}$. Both $\beta$ and $d$
are induced by conjugation by matrices in $\GL_n(K)$, see
\cite[Section~12.2, in particular the proof of Proposition~12.2.3]{C}.

In types $B_2$, $F_4$ and $G_2$ in characteristics $2$, $2$ and $3$,
respectively, there is also an exceptional graph automorphism $\rho$ interchanging
long and short root subgroups. Let $\delta$ be the involutory
permutation of $\Phi$ induced by $\rho$. It interchanges long and
short roots and preserves the sets of positive and negative roots.
The root elements may be chosen so that
\[
   x_\alpha(t)^\rho=
   \begin{cases}
      x_{\alpha^\delta}(t)   & \text{if $\alpha$ is long},\\
      x_{\alpha^\delta}(t^p) & \text{if $\alpha$ is short},
   \end{cases}
\]%
see \cite[Propositions~12.3.3 and~12.4.1]{C} and \cite[Section~2, p.~242]{NS}.
In particular, $\rho^2=\varphi$. Since $t\mapsto t^p$ permutes every
subfield $E$ of $K$, $\rho$ stabilises the subgroup
\[
   L(E)=\langle x_\alpha(t)\mid \alpha\in\Phi,\ t\in E\rangle
\]
and induces on $L(E)$ the exceptional graph automorphism given by
the same formula. Neither these groups nor the corresponding
Suzuki and Ree groups have outer diagonal automorphisms, see
\cite[Theorem~2.5.12]{GLS}.

We may choose $K$ and $F\in\Aut(L)$ so that
\begin{equation}\label{eq:fixedgroups}
        S=\langle\mathbf C_{U_+}(F),\mathbf C_{U_-}(F)\rangle,
\end{equation}
where $\mathbf C_{U_\pm}(F)$ denotes the subgroup of elements fixed
by $F$, see \cite[Definition~13.4.2 and Section~14.1]{C}.
Thus $F$ fixes $S$ pointwise and, if $F=1$, then $S=L$.
The choice of $K$ and $F$ depends only on $S$. We give some examples later to clarify our set-up.

We now choose $h\in gS$. By \cite[Theorem~30]{St}, if $S$ is
untwisted, then $g$ is a product of an inner, a diagonal, a graph
and a field automorphism. If $S$ is twisted, the graph automorphism
may be omitted by \cite[Theorem~36]{St}. As $S$ is the group of
inner automorphisms of $S$, the inner factor does not affect the
coset $gS$. Moreover, each ordinary graph automorphism commutes
with $\varphi$ and both normalise the group of diagonal
automorphisms. Thus we have the following two cases, where
$q=p^f$, $f\geq 1$ and $a\geq 0$.

\smallskip
\noindent\emph{Case 1.}
Suppose that $S$ is neither a Suzuki nor a Ree group and that,
if $S$ is untwisted, the graph automorphism in the above
decomposition of $g$ is ordinary, possibly trivial.
Here $K=\mathbb F_{q^{|\gamma|}}$ and $F=\gamma\varphi^f$,
where $\gamma$ is an ordinary graph automorphism, possibly the
identity. Observe that $|\gamma|\leq 3$, with equality only in
type $D_4$.

If $\gamma=1$, then $K=\mathbb F_q$, $F=1$ and $S=L$.
In this case, we may take $h=\beta\varphi^a d$, where $\beta$
is an ordinary graph automorphism and $d$ is a diagonal
automorphism of $L$, both possibly trivial.

If $\gamma\ne 1$, then $S$ is twisted. Its field automorphisms
are induced by powers of $\varphi$ and its diagonal automorphisms
by diagonal automorphisms of $L$ commuting with $F$, see
\cite[Section~2, p.~244]{NS}. Since $\varphi$ commutes with $F$
and normalises the group of diagonal automorphisms of $L$, it also
normalises the subgroup of those commuting with $F$. Thus, by
\cite[Theorem~36]{St}, we may take $h$ to be
the automorphism of $S$ induced by $\varphi^a d$, where $d$ is
a diagonal automorphism of $L$ commuting with $F$. Observe that
both $\varphi$ and $d$ commute with $F$ and stabilise $U_+$
and $U_-$. Thus, by \eqref{eq:fixedgroups}, they stabilise $S$.

Thus, in both cases, we have
\begin{equation}\label{eq:betaaction}
   u^h=u^{\beta\varphi^a d},\qquad\text{for every }u\in S,
\end{equation}
where $\beta=1$ whenever $\gamma\ne 1$.

\smallskip
\noindent\emph{Case 2.}
Suppose that $S$ is a Suzuki or Ree group, or that $S$ is
untwisted and the graph automorphism in the above decomposition
of $g$ is exceptional. Here $K=\mathbb F_q$ and $\rho$ is the exceptional graph automorphism
interchanging long and short root subgroups described above.
Recall that $\rho^2=\varphi$ and that there are no outer
diagonal automorphisms.

If $S=L$, then $F=1$ and we may take $h=\rho^a$ with $a$ odd,
since $\rho\varphi^b=\rho^{2b+1}$ for every non-negative integer $b$.

If $S\ne L$, then $S$ is a Suzuki or Ree group, $f$ is odd
and $F=\rho\varphi^{(f-1)/2}=\rho^f$. Observe that $\rho$
commutes with $F$ and stabilises both $U_+$ and $U_-$.
Thus, by \eqref{eq:fixedgroups}, $\rho$ stabilises $S$.
Since every field automorphism of $S$ is induced by a power
of $\varphi=\rho^2$, we may take $h$ to be the automorphism
of $S$ induced by $\varphi^b$, for some non-negative integer $b$.
As $\rho^f$ fixes $S$ pointwise, we have
\[
   u^h=u^{\varphi^b}=u^{\rho^{2b}}=u^{\rho^{2b+f}},
   \qquad\text{for every }u\in S.
\]
Since $f$ is odd, we may take $a=2b+f$ odd also in this case.

Thus, in both cases, we have
\begin{equation}\label{eq:rhoaction}
   u^h=u^{\rho^a}\quad\text{and}\quad u^{h^2}=u^{\varphi^a},
   \qquad\text{for every }u\in S.
\end{equation}

\smallskip
In Cases~1 and~2, we use the notation
\begin{equation}\label{eq:new}
   q=p^f,\qquad i=\gcd(a,f)\qquad\text{and}\qquad r=p^i.
\end{equation}
Thus $\mathbb F_r$ is the fixed field of $\varphi^a$ in $\mathbb F_q$.
We now give three examples to explain our set-up.

\smallskip
\noindent\emph{Examples.}
In the first two examples $L=\operatorname{PSL}_3(K)$ and
we use $3\times 3$ matrices modulo scalars.
Write $[A]$ for the image of $A\in\operatorname{SL}_3(K)$ in $L$
and let $x_{ij}(t)=[I+tE_{ij}]$, for $i\ne j$. Let $\tau$ be
the graph automorphism given by
\[
   [A]^\tau=[J(A^{-1})^{\mathsf T}J],\qquad
   J=\begin{pmatrix}0&0&1\\0&-1&0\\1&0&0\end{pmatrix}.
\]
A direct computation gives $x_{12}(t)^\tau=x_{23}(t)$, $x_{23}(t)^\tau=x_{12}(t)$ and  $x_{13}(t)^\tau=x_{13}(-t)$.

\smallskip
\noindent (i) Let $S=\operatorname{PSL}_3(q)$. Here
$K=\mathbb F_q$, $F=1$ and $S=L$. For the coset
$\tau S$ we take $h=\tau$. Thus $\gamma=1$, $\beta=\tau$,
$a=0$ and $r=q$. For the coset $\tau\varphi S$ we may take
$a=1$, giving $r=p$.

\smallskip
\noindent (ii) Let $S=\operatorname{PSU}_3(q)$, where $q>2$, with respect
to the hermitian form with matrix $J$. Here $K=\mathbb F_{q^2}$,
$L=\operatorname{PSL}_3(q^2)$ and $F=\tau\varphi^f$. Since $F$ fixes $S$ pointwise and
$\varphi^{2f}=1$, we have $\tau|_S=\varphi^f|_S$. Thus the graph
automorphism $\tau$ in (i) now occurs in the definition of $S$.
For $h=\tau|_S$ we have $\gamma=\tau$, $\beta=1$, $a=f$ and $r=q$.
For the highest root we have $x_{13}(t)^F=x_{13}(-t^q)$.
Since $x_{13}(t)\in U_+$, \eqref{eq:fixedgroups} gives $x_{13}(t)\in S$ if and only if $t^q=-t$.
If $v$ is a non-zero element of $K$ of trace zero over
$\mathbb F_q$, the solutions are precisely the elements of
$v\mathbb F_q$, since $t^q=-t$ if and only if $(t/v)^q=t/v$.

\smallskip
\noindent (iii) To illustrate Case~2, let $S=\operatorname{Sp}_4(q)$,
where $q=2^{2m}$ and $m\geq 3$ is odd. Here $K=\mathbb F_q$,
$F=1$ and $S=L$.
Take $h=\rho^m$. Thus $a=i=m$ and $r=2^m$. Since $h^2=\varphi^m$,
every element of $S$ fixed by $h$ has its entries in $\mathbb F_r$.
On $\operatorname{Sp}_4(r)$, the automorphism $h=\rho\varphi^{(m-1)/2}$
is the involution defining the Suzuki group, see
\cite[Definition~7.3.1]{BHR}. Hence
\[
   \mathbf C_S(h)=\mathbf C_{\operatorname{Sp}_4(r)}(h)
                  =\operatorname{Sz}(r).
\]

\smallskip
\noindent\textbf{Step 2. An upper bound on the centralisers in $S$. }
We claim that, for every $y\in gS$,
\begin{equation}\label{eq:centraliser}
                    |\mathbf C_S(y)|\leq r^{3n^2}.
\end{equation}
Write $y=hs$, with $s\in S$. In Case~1, since $\beta$ and $d$ are
induced by conjugation by matrices, it follows from
\eqref{eq:betaaction} that there exists $A\in\GL_n(K)$ such that
\[
                u^y=A^{-1}u^{\varphi^a}A,\qquad\text{for every }u\in S.
\]
In Case~2, $y^2=h^2s^hs$ and, by \eqref{eq:rhoaction},
$u^{h^2}=u^{\varphi^a}$ for every $u\in S$.
Thus the same equality holds with $y^2$ in
place of $y$ and $A=s^hs$. In particular, in both cases,
\[
            u^{\varphi^a}=AuA^{-1},\qquad
            \text{for every }u\in\mathbf C_S(y).
\]

Choose a maximal set $u_1,\ldots,u_b$ of elements of $\mathbf C_S(y)$
linearly independent over $K$ as matrices. Given $u\in\mathbf C_S(y)$,
write $u=\sum_{j=1}^b t_ju_j$, with $t_1,\ldots,t_b\in K$. Then
\[
   \sum_{j=1}^b t_j^{p^a}Au_jA^{-1}
      =u^{\varphi^a}=AuA^{-1}
      =\sum_{j=1}^b t_jAu_jA^{-1}.
\]
Since the matrices $Au_jA^{-1}$ are linearly independent over $K$,
we obtain $t_j^{p^a}=t_j$ for every $j$. Write $|K|=p^m$, where $m=ef$ and $e\in\{1,2,3\}$. Since
$i=\gcd(a,f)$ by~\eqref{eq:new}, we have
\[
   \gcd(a,m)=i\gcd(a/i,e)\leq ei\leq 3i.
\]
Thus the fixed field of $\varphi^a$ in $K$ has order
$p^{\gcd(a,m)}\leq p^{3i}=r^3$. Each coefficient $t_j$ belongs to this
field and each element of $\mathbf C_S(y)$ is uniquely determined
by its coefficients $t_1,\ldots,t_b$. Thus $|\mathbf C_S(y)|\leq r^{3b}\leq r^{3n^2}$,
since $b\leq\dim_K\mathrm M_n(K)=n^2$. This proves \eqref{eq:centraliser}.

By hypothesis, there exists $y\in gS$ having order divisible by an
odd prime. All the elements of $y^S$ have this property. Thus
\[
            d(S,g)\geq\frac{|y^S|}{|S|}
            =\frac{1}{|\mathbf C_S(y)|}\geq\frac{1}{r^{3n^2}}.
\]
Recall that $n=|\Phi|+\operatorname{rank}(\Phi)$ depends only on
the root system $\Phi$, which we have fixed at the beginning of
the proof. Thus, if $r\leq 2n^{2n-2}+1$, we obtain
\[
   d(S,g)\geq\frac{1}{(2n^{2n-2}+1)^{3n^2}},
\]
which proves the assertion in this case.

\medskip
\noindent\textbf{Step 3. The choice of a conjugacy class when $r$ is large. }
Suppose that $(r-1)/2>n^{2n-2}$. In view of
Lemma~\ref{lem:matrices}, it suffices to find $c\in S$ of order at
least $(r-1)/2$, relatively prime to $2p$, with $c^h\in c^S$.
Indeed, $h\in gS$ and hence $c^h\in c^S$ if and only if $c^g\in c^S$.

\smallskip
\noindent\emph{Case 1.}
We shall find $c$ in the image of a homomorphism
$\psi\colon\operatorname{SL}_2(q)\to S$. Recall from Case~1 of
Step~1 that $K=\mathbb F_{q^{|\gamma|}}$ and $F=\gamma\varphi^f$.
By \eqref{eq:betaaction} and \eqref{eq:new}, we have
\[
   u^h=u^{\beta\varphi^a d}\quad (u\in S),\qquad
   q=p^f,\qquad i=\gcd(a,f),\qquad r=p^i.
\]
Here $\gamma$ and $\beta$ are ordinary graph automorphisms,
$d$ is a diagonal automorphism and $\beta=1$ whenever $\gamma\ne 1$.

Let $\alpha$ be the highest root of $\Phi$. Since every symmetry
of the Dynkin diagram preserving root lengths permutes the positive
roots and preserves their heights, it fixes $\alpha$. Thus
$\gamma$ and $\beta$ stabilise the root subgroups corresponding to
$\alpha$ and $-\alpha$.

We first determine which elements of these two root subgroups
belong to $S$. By Step~1, there exists $\epsilon\in\{1,-1\}$ such
that, for every $s\in K$,
\[
   x_{\pm\alpha}(s)^\gamma=x_{\pm\alpha}(\epsilon s)
   \quad\text{and hence}\quad
   x_{\pm\alpha}(s)^F=x_{\pm\alpha}(\epsilon s^q).
\]
As $F$ fixes $S$ pointwise and $x_{\pm\alpha}(s)\in U_\pm$,
it follows from \eqref{eq:fixedgroups} that
$x_{\pm\alpha}(s)\in S$ if and only if $\epsilon s^q=s$.

Choose $v\in K^\times$ with $\epsilon v^q=v$. If $\epsilon=1$,
take $v=1$. If $\epsilon\ne 1$, then $\gamma$ induces an involution
on each of the two root subgroups. As $|\gamma|\leq 3$, we have
$|\gamma|=2$. In this case we may take any non-zero element of
$\mathbb F_{q^2}$ of trace zero over $\mathbb F_q$, as in
Example~\textup{(ii)} of Step~1. Now
\[
   \epsilon s^q=s\quad\Longleftrightarrow\quad
   (s/v)^q=s/v\quad\Longleftrightarrow\quad s\in v\mathbb F_q.
\]
Since $\epsilon(v^{-1})^q=v^{-1}$, we may equally well use $v^{-1}$
in place of $v$. We use $v$ for $\alpha$ and $v^{-1}$ for $-\alpha$
so that the two changes of parameter arise from a single conjugation.

Indeed, write
\[
   X(t)=\begin{pmatrix}1&t\\0&1\end{pmatrix},\qquad
   Y(t)=\begin{pmatrix}1&0\\t&1\end{pmatrix}.
\]
By \cite[Theorem~6.3.1]{C}, there is a homomorphism
$\theta\colon\operatorname{SL}_2(K)\to L$ with
$\ker\theta\leq\{I,-I\}$ such that $\theta(X(t))=x_\alpha(t)$ and
$\theta(Y(t))=x_{-\alpha}(t)$, for every $t\in K$. Let
$D=\operatorname{diag}(1,v)$ and, for $A\in\operatorname{SL}_2(q)$,
let $\psi(A)=\theta(D^{-1}AD)$. Then, for every $t\in\mathbb F_q$,
\[
   \psi(X(t))=x_\alpha(vt)\qquad\text{and}\qquad
   \psi(Y(t))=x_{-\alpha}(v^{-1}t).
\]
Both elements belong to $S$. Since the matrices $X(t)$ and $Y(t)$,
with $t\in\mathbb F_q$, generate $\operatorname{SL}_2(q)$, we have
$\psi(\operatorname{SL}_2(q))\leq S$. Moreover,
$\ker\psi\leq\{I,-I\}$.

We now determine the action of $h$ on the image of $\psi$.
Recall from Step~1 that $\beta$ multiplies the parameters in both
root subgroups by the same sign $\epsilon_\alpha$, whereas $d$
multiplies them by $\lambda_\alpha$ and $\lambda_\alpha^{-1}$,
respectively. Thus, writing $\lambda=\epsilon_\alpha\lambda_\alpha
v^{p^a-1}$, we obtain from \eqref{eq:betaaction}, for every
$t\in\mathbb F_q$,
\[
   \begin{aligned}
   x_\alpha(vt)^h
      &=x_\alpha(\epsilon_\alpha\lambda_\alpha (vt)^{p^a})
        =x_\alpha(v\lambda t^{p^a}),\\
   x_{-\alpha}(v^{-1}t)^h
      &=x_{-\alpha}(\epsilon_\alpha\lambda_\alpha^{-1}(v^{-1}t)^{p^a})
        =x_{-\alpha}(v^{-1}\lambda^{-1}t^{p^a}).
   \end{aligned}
\]
Taking $t=1$ in the first equality, we have
$x_\alpha(v\lambda)=x_\alpha(v)^h\in S$. Hence
$v\lambda\in v\mathbb F_q$ and so $\lambda\in\mathbb F_q^\times$.

Let $B=\operatorname{diag}(1,\lambda)\in\GL_2(q)$.
Conjugation by $B$ maps $X(t)$ to $X(\lambda t)$ and $Y(t)$ to
$Y(\lambda^{-1}t)$. Thus the preceding equalities give
\begin{equation}\label{eq:psiaction}
   \psi(A)^h=\psi(B^{-1}A^{\varphi^a}B),\qquad
   \text{for every }A\in\operatorname{SL}_2(q),
\end{equation}
since the two sides agree on the generators $X(t)$ and $Y(t)$.

Since $\mathbb F_r$ is the fixed field of $\varphi^a$ in
$\mathbb F_q$, we have $A^{\varphi^a}=A$ for every
$A\in\operatorname{SL}_2(r)$. In view of \eqref{eq:psiaction},
we therefore seek a matrix $A\in\operatorname{SL}_2(r)$ of the
required order such that $B^{-1}AB$ is conjugate to $A$ in
$\operatorname{SL}_2(q)$.

If $r$ is even, let $k=r-1$. If $r$ is odd, let $k$ be the odd
one of the two consecutive integers $(r-1)/2$ and $(r+1)/2$.
Thus $k\geq(r-1)/2$ and $k$ divides either $r-1$ or $r+1$.
In particular, $\gcd(k,2p)=1$. As $\mathbb F_{r^2}^\times$ is cyclic
of order $r^2-1$, we may choose $z\in\mathbb F_{r^2}^\times$ of
order $k$.
Since $z^r$ is either $z$ or $z^{-1}$, we have
$z+z^{-1}\in\mathbb F_r$. Let
\[
   A=\begin{pmatrix}0&-1\\1&z+z^{-1}\end{pmatrix}
     \in\operatorname{SL}_2(r)\leq\operatorname{SL}_2(q).
\]
The eigenvalues of $A$ are $z$ and $z^{-1}$ and are distinct,
since $k$ is odd and $k>1$. Thus $|A|=k$.

It remains to show that we can replace $B$ by a matrix of
determinant $1$ without changing $B^{-1}AB$. To this end, we
claim that the determinant map from $\mathbf C_{\GL_2(q)}(A)$
to $\mathbb F_q^\times$ is surjective.
If $z\in\mathbb F_q$, the claim follows by taking diagonal matrices
with respect to an eigenbasis of $A$. Otherwise $z^q$ is the
other root of the characteristic polynomial of $A$. Thus $z^q=z^{-1}$
and
$\{1,z\}$ is a basis of $\mathbb F_{q^2}$ over $\mathbb F_q$. For
$s,t\in\mathbb F_q$, we have
\[
           \det(sI+tA)=(s+tz)(s+tz^q)=(s+tz)^{q+1}.
\]
Thus the claim follows from the surjectivity of the norm from
$\mathbb F_{q^2}$ to $\mathbb F_q$, since $sI+tA$ commutes with $A$.

Choose $C\in\mathbf C_{\GL_2(q)}(A)$ with
$\det C=(\det B)^{-1}$ and let $P=CB$. Then
$P\in\operatorname{SL}_2(q)$ and $P^{-1}AP=B^{-1}AB$.
Taking $c=\psi(A)$, we obtain from \eqref{eq:psiaction}
\[
   c^h=\psi(B^{-1}AB)=\psi(P^{-1}AP)=c^{\psi(P)}\in c^S.
\]
Finally, as $|\ker\psi|\leq 2$ and $|A|$ is odd,
we have $|c|=|A|=k$, as required.

\smallskip
\noindent\emph{Case 2.}
We shall find $c$ in a Suzuki or Ree subgroup of $S$ centralised by $h$.
Recall from Case~2 of Step~1 that $K=\mathbb F_q$ and that $\rho$
is the graph automorphism interchanging long and short root
subgroups, with $\rho^2=\varphi$. By \eqref{eq:rhoaction}
and \eqref{eq:new}, we have
\[
   u^h=u^{\rho^a}\quad (u\in S),\qquad
   q=p^f,\qquad i=\gcd(a,f),\qquad r=p^i.
\]
Since $a$ is odd, so is $i=\gcd(a,f)$.

Since $i$ divides $f$, we have $\mathbb F_r\subseteq\mathbb F_q$.
For each sign, let $U_\pm(r)$ be the subgroup of $U_\pm$ generated
by the corresponding root elements with parameters in $\mathbb F_r$.
Let
\[
   T=\langle\mathbf C_{U_+(r)}(\rho^i),
             \mathbf C_{U_-(r)}(\rho^i)\rangle.
\]
Since $i$ is odd, we have $\rho^i=\rho\varphi^{(i-1)/2}$.
Thus $T$ is the Suzuki or Ree group of the corresponding type
over $\mathbb F_r$, by \cite[Definition~13.4.2]{C}. For instance,
in Example~\textup{(iii)} of Step~1, we have $i=m$ and
$T=\operatorname{Sz}(r)$.

We claim that $T\leq\mathbf C_S(h)$. Indeed, since $i$ divides
both $f$ and $a$, every element fixed by $\rho^i$ is fixed by
both $\rho^f$ and $\rho^a$. As $F$ is either $1$ or $\rho^f$, we have
\[
   \mathbf C_{U_\pm(r)}(\rho^i)\leq\mathbf C_{U_\pm}(F)
\]
and hence $T\leq S$ by \eqref{eq:fixedgroups}. Moreover, $\rho^a$
fixes $T$ pointwise and hence so does $h$ by \eqref{eq:rhoaction}.

To find an element of $T$ of order $r-1$, we use Wilson's matrix
representations of the Suzuki and Ree groups over $\mathbb F_r$.
In each representation, let $D$ be the subgroup of $T$ consisting
of the elements represented by diagonal matrices. The following
table gives the dimension of the representation and the structure
of $D$, see \cite[Theorem~1]{W}. Here $C_m$ denotes a cyclic group
of order $m$.
\[
   \renewcommand{\arraystretch}{1.15}
   \begin{array}{c@{\qquad}c@{\qquad}c@{\qquad}c@{\qquad}c}
   \Phi & p & T & \text{Dimension} & D \\
   \hline
   B_2 & 2 & {}^2B_2(r)=\operatorname{Sz}(r) & 4
       & C_{r-1} \\
   G_2 & 3 & {}^2G_2(r) & 7
       & C_{r-1} \\
   F_4 & 2 & {}^2F_4(r) & 26
       & C_{r-1}\times C_{r-1}
   \end{array}
\]
In the first two cases, let $z$ be a generator of $D$. In the third
case, let $z$ be a generator of one of the two direct factors of $D$.
Thus $|z|=r-1$ in all three cases.

If $p=2$, we take $c=z$, since $r-1$ is odd. If $p=3$, then
$r=3^i\equiv 3\pmod 4$, since $i$ is odd. In this case we take
$c=z^2$, which has odd order $(r-1)/2$. In either case,
$|c|\geq (r-1)/2$, $\gcd(|c|,2p)=1$ and $c^h=c$, as required.

\smallskip
In both cases Lemma~\ref{lem:matrices} gives $d(S,g)\geq 1/(2\,n!)$.
Since $n$ depends only on $\Phi$ and there are only finitely many
possibilities for $\Phi$, the result follows.
\end{proof}

\section{Proof of Theorem~\ref{thm:main}}\label{sec:proof}

Let $S$ be a finite non-abelian simple group and let $g\in\Aut(S)$
with $d(S,g)>0$. Since $d(S,g)\geq 1/|S|$, we may exclude
any finite number of groups. In particular, we may exclude the
sporadic groups, the Tits group and $\operatorname{Alt}(6)$. For the remaining
alternating groups the result follows from \cite[Lemma~20]{LO}.
By the classification of the finite simple groups, it remains to
consider the groups of Lie type.
 If $S$ is a classical group of natural dimension at least $14$,
then $d(S,g)\geq 2/245$ by Proposition~\ref{prop:classical}.
Every other classical group has absolute rank at most $12$ and
every exceptional group of Lie type has absolute rank at most $8$.
Thus Proposition~\ref{prop:bounded}, with $\ell=12$, completes the
proof.\qed

\section*{Use of generative AI}
We used ChatGPT to help draft this paper.

\filbreak

\end{document}